\documentclass[reqno,final,11pt]{amsart}
\usepackage{natbib}  
\usepackage{fancyhdr} 
\usepackage{color} 
\usepackage{hyperref} 
\usepackage{graphicx} 
\usepackage{geometry}
\usepackage[utf8]{inputenc}
\usepackage[T1]{fontenc}
\usepackage{verbatim}

\usepackage{mathrsfs}
\usepackage{tikz}
\usetikzlibrary{calc,shapes,backgrounds,arrows}
\usepackage{amssymb}

\definecolor{aleacolor}{rgb}{0.16,0.59,0.78}

\hypersetup{
breaklinks,
colorlinks=true,
linkcolor=aleacolor,
urlcolor=aleacolor,
citecolor=aleacolor}

\renewcommand{\cite}{\citet}

\theoremstyle{plain}
\newtheorem{theorem}{Theorem}[section]                                          
                          
\newtheorem{lemma}[theorem]{Lemma}
\newtheorem{corollary}[theorem]{Corollary}

\theoremstyle{definition}
\newtheorem{definition}[theorem]{Definition}
\theoremstyle{remark}
\newtheorem{remark}[theorem]{Remark}

\makeatletter \@addtoreset{equation}{section} \makeatother
\renewcommand\theequation{\thesection.\arabic{equation}}
\renewcommand\thefigure{\thesection.\arabic{figure}}
\renewcommand\thetable{\thesection.\arabic{table}}

\newcommand{\aleaIndex}[1]{\href{http://alea.impa.br/english/index_v18.htm}{\bf 18}}
\newcommand{\aleaDOI}[1]{\href{https://doi.org/10.30757/ALEA.v18-}{DOI: 10.30757/ALEA.v18-}}

\begin{document}

\title[On Bennett-Hoeffding Inequalities]{On Bennett-Hoeffding Inequalities with Higher Moments}

\author{Gantsooj Batzaya}
\address{Department of Mathematics, National University of Mongolia, Mongolia.}
\email{gbatzaya@num.edu.mn} 

\author{Gombodorj Bayarmagnai}
\address{Department of Mathematics, National University of Mongolia, Mongolia.}
\email{bayarmagnai@num.edu.mn} 

\author{Tserenlkham Tegshjargal}
\address{Department of Mathematics, National University of Mongolia, Mongolia.}
\email{24M1NUM0262@stud.num.edu.mn} 

\thanks{First Author has been supported by some agency. Second Author and Third Author have been supported by some other grant}
\subjclass[2010]{60E15; 60F10} 
\keywords{Concentration inequalities, large deviations, Hoeffding's inequality, Bennett's inequality, higher moments, moment-generating functions, partly dependent random variables}

\begin{abstract}
We establish two moment-based concentration inequalities for potentially dependent random variables: the first generalizes Hoeffding’s inequality, while the second provides a refinement of Bennett-type bounds. In the independent case, our results recover the inequality of Light et al. and imply corresponding inequalities of Janson.  
\end{abstract}

\maketitle

\section{Introduction}

Concentration inequalities are fundamental tools for bounding the tail probabilities of sums of random variables. For independent random variables, classical results such as Hoeffding’s and Bennett’s inequalities provide such bounds under boundedness and moment assumptions (see, e.g., \cite{Hoeffding1994}, \cite{AlonSpencer2004}, and \cite{Bennett1962}).

In many applications, however, the random variables of interest may be dependent. Fractional covering methods provide a natural framework for incorporating such dependence into concentration inequalities (see, e.g., \cite{JansonLuczakRucinski2000} and \cite{JansonRucinski2002}). In particular, the fractional chromatic number plays a central role in this approach; see, for example, \cite{Janson2004}. Furthermore, incorporating moment information in addition to bounds on the ranges of the variables can lead to sharper concentration inequalities. Motivated by these observations, we develop two concentration inequalities that combine fractional covering methods with moment-based refinements.

Our first result establishes a refined Hoeffding-type inequality for sums of bounded, possibly dependent random variables. For every $t>0$,
\[
\mathbb P(X\geqslant\mathbb EX+t)
\leqslant
\exp\Bigg\{
-\frac{2t^2}{
\chi^*(\mathscr A)
\displaystyle\sum_{\alpha\in\mathscr A}
(b_\alpha-a_\alpha)^2 C_{\alpha,t}}
\Bigg\},
\]
where $C_{\alpha,t}\in(0,1]$ is an explicit factor determined by the moment information and the bounds of the variables. Since $C_{\alpha,t} \leqslant 1$, this estimate is at least as strong as the corresponding Hoeffding-type bound with the same dependence factor. In the independent case, it recovers the inequality of Light et al. (Theorem 2,~\cite{Light2023}) and implies Janson's inequality (Theorem 2.1,~\cite{Janson2004}).

Our second result establishes a Bennett-type inequality for random variables bounded above. Let \(\psi\) be determined by the assumed moment bounds, and define
\[
M_t:= \max_{\substack{y\geqslant0\\
\psi'(y)+tc=e^y}}
\bigl[\psi(y)-\psi'(y)+tc(y-1)\bigr].
\]
Then, for every \(t>0\),
\[
\mathbb P(X\geqslant\mathbb EX+t)
\leqslant
\exp\Big\{-\frac{M_t}{Wbc}\Big\},
\]
where $W$ is the total weight of a proper exact fractional cover and $c=b^{p-1}/S$. Under an additional sign condition on the odd-order moment bounds, the equation defining $M_t$ has a unique positive solution, yielding an explicit expression for the bound. In particular, our result recovers Janson's concentration
inequality (Theorem 3.4,~\cite{Janson2004}).

The paper is organized as follows. Section 2 presents the preliminary definitions and auxiliary results. Section 3 establishes our first main result, a refined concentration inequality for bounded random variables. Section 4 develops our second main result, a Bennett-type concentration inequality.

\section{Preliminaries}

Throughout this paper, an empty sum is understood to be zero.
\begin{definition}
For every positive integer $p$, we define
\[
T_{p}(x):=\exp (x)-\sum_{j=0}^{p-2} \frac{x^{j}}{j!}.
\]
\end{definition}
In particular, $T_1(x)=\exp(x)$. The function $T_p$ is useful in our analysis.

\begin{lemma}[\cite{Light2023}, Theorem 1] 
\label{lemm:main}
Let $p\geqslant 1$ be an integer, let $b>0$, and let $X\in L^p$ satisfy $\mathbb{P}[X\leqslant b]=1$. Then, for every $s\geqslant 0$,
\begin{equation}
\label{eq:main}
\mathbb{E} \exp(sX) \leqslant \frac{\mathbb{E}\max(X^p,0)}{b^p}T_{p+1}(sb) +\mathbb{E}\Big[\sum_{j=0}^{p-1}\frac{s^jX^j}{j!}\Big].
\end{equation}
\end{lemma}
\begin{proof}
See \cite{Light2023}, Theorem 1
\end{proof}

Throughout the paper, $\mathscr{A}$ denotes a nonempty finite index set.

\begin{definition}
Let $\mathscr{A}$ be an index set and let $\{Y_{\alpha}\}_{\alpha\in\mathscr{A}}$ be a family of random variables.
\begin{itemize}
\item A family $\{\mathscr{A}_j\}_j$ of subsets of $\mathscr{A}$ is called a \emph{cover} of $\mathscr{A}$ if $\cup_j \mathscr{A}_j=\mathscr{A}$.
\item A family $\{(\mathscr{A}_j,w_j)\}_j$, where $\mathscr{A}_j\subseteq\mathscr{A}$ and $w_j\in[0,1]$, is called a \emph{fractional cover} of $\mathscr{A}$ if $\sum_j w_j\mathbf{1}_{\mathscr{A}_j}\geqslant \mathbf{1}_{\mathscr{A}}$.
\item A fractional cover $\{(\mathscr{A}_j,w_j)\}_j$ is called \emph{exact} if $\sum_j w_j\mathbf{1}_{\mathscr{A}_j}=\mathbf{1}_{\mathscr{A}}$.
\item A (fractional) cover is called \emph{proper} if, for every set $\mathscr{A}_j$ in the cover, the random variables $\{Y_{\alpha}\}_{\alpha\in\mathscr{A}_j}$ are independent.
\item Let $\chi(\mathscr{A})$ denote the minimum cardinality of a proper cover of $\mathscr{A}$.
\item Let $\chi^*(\mathscr{A})$ denote the infimum of $\sum_j w_j$ over all proper fractional covers $\{(\mathscr{A}_j,w_j)\}_j$ of $\mathscr{A}$.
\end{itemize}
\end{definition}

Both $\chi(\mathscr{A})$ and $\chi^*(\mathscr{A})$ depend not only on the index set $\mathscr{A}$ but also on the dependence structure of the family $\{Y_{\alpha}\}_{\alpha\in\mathscr{A}}$. Unlike Janson~\cite{Janson2004}, who defines $\chi^*(\mathscr{A})$ using a minimum, we use an infimum in our definition. 

\begin{lemma}[\cite{Janson2004}, Lemma 3.1] 
\label{lem:31}
If $\left\{\left(\mathscr{A}_{j}, w_{j}\right)\right\}_{j}$ is an exact fractional cover of $\mathscr{A}$, and $x_{\alpha}, \alpha \in \mathscr{A}$, are any numbers, then
\[
\sum_{\alpha \in \mathscr{A}} x_{\alpha}=\sum_{j} w_{j} (\sum_{\alpha \in \mathscr{A}_{j}} x_{\alpha}).
\]
In particular, $|\mathscr{A}|=\sum_{j} w_{j} |\mathscr{A}_j|$.
\end{lemma}
\begin{proof}
See \cite{Janson2004}, Lemma 3.1
\end{proof}

\begin{lemma}[\cite{Janson2004}, Lemma 3.2]
\label{lemm:exact}
If $\left\{\left(\mathscr{A}_{j}, w_{j}\right)\right\}_{j}$ is a fractional cover, we can replace each $\left(\mathscr{A}_{j}, w_{j}\right)$ by one or several $\left(\mathscr{A}_{j k}, w_{j k}\right)$ with $\mathscr{A}_{j k} \subseteq \mathscr{A}_{j}$ and $\sum_{k} w_{j k}=w_{j}$ such that $\left\{\left(\mathscr{A}_{j k}, w_{j k}\right)\right\}_{j k}$ is an exact fractional cover.
\end{lemma}
\begin{proof}
See \cite{Janson2004}, Lemma 3.2.
\end{proof}

\begin{lemma} 
$1\leqslant \chi^*(\mathscr{A})\leqslant \chi(\mathscr{A})$ and $\chi^*(\mathscr{A})=1$ if and only if the family $\{Y_\alpha\}_{\alpha\in\mathscr{A}}$ is independent.
\end{lemma}
\begin{proof}
See \cite{Janson2004}.
\end{proof}

\section{Hoeffding type inequalities}

In this section, we establish Hoeffding-type concentration inequalities using higher-moment information for sums of partly dependent random variables.

\begin{definition}
Let $f(x)=\sum_{n=0}^{\infty} \frac{a_n}{n!} x^n$ be a power series. 
We say that $f$ is log-convex if its coefficient sequence $(a_n)_{n\geqslant 0}$ is log-convex, that is,
\[
a_{n+2}a_n\geqslant a_{n+1}^2
\]
for every $n\geqslant 0$. 
\end{definition}

\begin{lemma}
\label{lemm:logconvex}
Let $f(x)=\sum_{n=0}^{\infty} \frac{a_n}{n!} x^n$ be a log-convex power series with radius of convergence $R$. Then:
\begin{itemize}
\item $f^{(k)}$ is log-convex for every $k\geqslant 0$.
\item If $a_n>0$ for all $n\geqslant 0$, then $f'/f$ is nondecreasing on $[0, R)$. 
\end{itemize}
\end{lemma}
\begin{proof}
By the term-by-term differentiation, 
\[
f^{(k)}(y) = \sum_{n=0}^\infty a_{n+k} \frac{y^n}{n!}.
\]
Since $(a_n)_{n\geqslant 0}$ is log-convex, $a_{n+k+2}a_{n+k}\geqslant a_{n+k+1}^2$
for every $n, k\geqslant 0$. Hence the coefficient sequence $(a_{n+k})_{n\geqslant 0}$ is log-convex, and therefore $f^{(k)}$ is log-convex. 

For the second assertion, fix $y \geqslant 0$ and define  
\[
F(x):= x^2 f(y) + 2x f^{\prime}(y) + f^{\prime\prime}(y). 
\]
By the given assumption, we have
\begin{align*}
F(x) &= \sum_{n=0}^\infty \left(a_n x^2 + 2a_{n+1} x + a_{n+2}\right) \frac{y^n}{n!} \\
&=\sum_{n=0}^\infty \left(a_n \Big[x+\frac{a_{n+1}}{a_n}\Big]^2+\frac{a_{n+2}a_n-a_{n+1}^2}{a_n}\right) \frac{y^n}{n!} \geqslant 0
\end{align*}
for any $x \in \mathbb{R}$. Thus we find 
\[
\Big[\frac{f^{\prime}(y)}{f(y)}\Big]^{\prime}=\frac{f^{\prime\prime}(y)}{f(y)}-\frac{f^{\prime}(y)^2}{f(y)^2}= \frac{1}{f(y)} F\Big(-\frac{f^{\prime}(y)}{f(y)}\Big) \geqslant 0. 
\]
Therefore, $f'/f$ is nondecreasing on $[0,R)$.
\end{proof}

We apply Lemma~\ref{lemm:logconvex} to a power series with truncated-moment coefficients to obtain bounds on $f''/f'$, leading to the following concentration inequality.

\begin{theorem}\label{thm:1}
Let $b>0$, let $p\geqslant 1$ be an integer, and let $X$ be a random variable taking values in $[0,b]$ with $\mathbb{P}[X>0]>0$. Define
\[
f(x):= \sum_{n=0}^\infty \mathbb{E}\Big[\Big(\frac{X}{b}\Big)^{\min(n,p)} \Big]\frac{x^n}{n!}.
\]
Then $f''/f'$ is nondecreasing on $[0,\infty)$, and for every $y\geqslant 0$,
\[
0<\frac{f''(y)}{f'(y)}\leqslant 1.
\]
Moreover, for every $s\geqslant 0$,
\[
\mathbb{E}\exp\bigl(s(X-\mathbb{E}X)\bigr) \leqslant \exp \Big\{\frac{s^2b^2}{8} \Big[\frac{f''(sb)}{f'(sb)}\Big]^2 \Big\}.
\]
\end{theorem}
\begin{proof}
The proof follows the method of \cite{Light2023}, with some modifications. Set $Y:=X/b$. Then $0\leqslant Y\leqslant 1$. Define
\[
a_n:=\mathbb{E}[Y^{\min(n,p)}].
\]
We have $a_0=1$ and for $n\geqslant 1$, we find
\[
\mathbb{P}[Y^{\min(n,p)}>0] \geqslant \mathbb{P}[Y>0]=\mathbb{P}[X>0]>0.
\]
Therefore, $a_n=\mathbb{E}[Y^{\min(n,p)}]>0$ for every $n\geqslant 0$. Since $0\leqslant Y\leqslant 1$, we have \[Y^{\min(n+1,p)} \leqslant Y^{\min(n,p)}.\] Hence we get $a_{n+1}\leqslant a_n$ for all $n\geqslant 0$. Now we prove that $(a_{n})_{n\geqslant 0}$ is log-convex. 

For $0\leqslant n\leqslant p-2$, the Cauchy--Schwarz inequality gives
\begin{align*}
a_{n+1}^2 =\mathbb{E}[Y^{n+1}]^2 =\mathbb{E}[Y^{n/2}Y^{(n+2)/2}]^2 \leqslant \mathbb{E}[Y^n]\mathbb{E}[Y^{n+2}] =a_na_{n+2}.
\end{align*}
For $n=p-1$, since $a_{n+1}\leqslant a_{n}$ and $a_{n+2}=a_{n+1}$, it follows that
\[
a_{n+2}a_{n}=a_{n+1}a_{n}\geqslant a_{n+1}^2.
\]
Finally, for $n\geqslant p$, $a_n=a_{n+1}=a_{n+2}=\mathbb{E}[Y^p]$, and therefore $a_{n+2}a_n=a_{n+1}^2$. Thus $f$ is log-convex. So by lemma~\ref{lemm:logconvex}, $f''/f'$ is nondecreasing on $[0,\infty)$.

Differentiating the power series for $f$ twice gives
\[
f'(y) = \sum_{n=0}^{\infty}a_{n+1}\frac{y^n}{n!}, \qquad f''(y) = \sum_{n=0}^{\infty}a_{n+2}\frac{y^n}{n!}.
\]
For $y\geqslant 0$, all terms are nonnegative, and since $a_{n+2}\leqslant a_{n+1}$, we find
$0<f''(y)\leqslant f'(y)$.

For the last assertion, we have
\[
\frac{\mathbb{E}[X^{p}]}{b^{p}} T_{p+1}(x)+\sum_{j=0}^{p-1} \frac{\mathbb{E}[X^{j}]}{b^{j}} \frac{x^j}{j!}=\sum_{n=0}^\infty a_n \frac{x^n}{n!}=f(x). 
\]
By lemma~\ref{lemm:main}, for all $s \geqslant 0$, we have
\[
\mathbb{E} \exp(sX) \leqslant \frac{\mathbb{E} X^{p}}{b^{p}} T_{p+1}(s b)+\mathbb{E}\Bigg[\sum_{j=0}^{p-1} \frac{s^{j} X^{j}}{j!}\Bigg] =f(sb).
\]
Define $\phi(x):=\log f(x)$. We have $f(x)>0$ for $x\geqslant 0$, so $\phi$ is well-defined on $[0,\infty)$. Moreover,
\[
\phi(0)=\log f(0)=0, \qquad  \phi'(0)=\frac{f'(0)}{f(0)} =\frac{\mathbb{E}[X]}{b}.
\]
For $y\geqslant 0$, set
\[
A:=\frac{f''(y)}{f(y)} \geqslant 0, \qquad B:=\frac{f'(y)}{f(y)}>0.
\]
By $0\leqslant (\frac{A}{2B}-B)^2$, we find $A-B^2\leqslant \frac14({A}/{B})^2$.
Therefore,
\[
\phi''(y) = \frac{f''(y)}{f(y)} -\left[\frac{f'(y)}{f(y)}\right]^2 \leqslant \frac14 \left[\frac{f''(y)}{f'(y)}\right]^2.
\]
Since $f''/f'$ is nondecreasing on $[0,\infty)$ and $0\leqslant y\leqslant sb$, we obtain
\[
\phi''(y) \leqslant \frac14 \left[\frac{f''(y)}{f'(y)}\right]^2 \leqslant \frac14 \left[\frac{f''(sb)}{f'(sb)}\right]^2.
\]
Applying Taylor's theorem to $\phi$ on $[0,sb]$, there exists $\theta\in[0,sb]$ such that
\begin{align*}
\phi(sb) =\phi(0)+sb\,\phi'(0) +\frac{s^2b^2}{2}\phi''(\theta) \leqslant s\mathbb{E}[X] +\frac{s^2b^2}{8} \left[\frac{f''(sb)}{f'(sb)}\right]^2.
\end{align*}
Consequently,
\[
\log\mathbb{E} \exp(sX) \leqslant \phi(sb) \leqslant s\mathbb{E}[X] +\frac{s^2b^2}{8} \left[\frac{f''(sb)}{f'(sb)}\right]^2.
\]
Subtracting $s\mathbb{E}[X]$ from both sides and exponentiating completes the proof.
\end{proof}

We now extend the preceding concentration inequality to sums of bounded random variables with a general dependence structure. The dependence is accounted for by the fractional covering parameter $\chi^*(\mathscr{A})$. Our first main result provides upper- and lower-tail bounds for such sums.

\begin{theorem}
Let $\{Y_{\alpha}\}_{\alpha\in\mathscr{A}}$ be a family of random variables satisfying
\[
\mathbb{P}(a_\alpha\leqslant Y_\alpha\leqslant b_\alpha)=1, \qquad \mathbb{P} (Y_\alpha>a_\alpha)>0,
\] 
where $a_\alpha<b_\alpha$ are real numbers. Let $p_\alpha\geqslant 2$
be an integer for every $\alpha\in\mathscr{A}$, and set
\[
X=\sum_{\alpha\in\mathscr{A}}Y_\alpha, \qquad c_\alpha=b_\alpha-a_\alpha.
\]
Define
\[
f_\alpha(x) = \sum_{n=0}^{\infty} \mathbb{E}\Big[\Big(\frac{Y_\alpha-a_\alpha}{c_\alpha}\Big)^{\min(n,p_\alpha)}\Big]\frac{x^n}{n!}
\]
and
\[
\theta_\alpha = \frac{4tc_\alpha}{\displaystyle\sum_{\beta\in\mathscr{A}}
\Big(\frac{\mathbb{E}[(Y_\beta-a_\beta)^2]}{\mathbb{E}[Y_\beta-a_\beta]}\Big)^2}.
\]
Then, for every $t>0$,
\[
\mathbb{P}(X\geqslant \mathbb{E}X+t) \leqslant \exp\Bigg\{-\frac{2t^2}{\displaystyle \chi^*(\mathscr{A})\sum_{\alpha\in\mathscr{A}} c_\alpha^2 \Big[\frac{f_\alpha''(\theta_\alpha)}{f_\alpha'(\theta_\alpha)}\Big]^2}\Bigg\}.
\]
If, in addition, $\mathbb{P}(Y_\alpha<b_\alpha)>0$ for every $\alpha\in\mathscr{A}$, define
\[
g_\alpha(x) = \sum_{n=0}^{\infty} \mathbb{E}\Big[\Big(\frac{b_\alpha-Y_\alpha}{c_\alpha}\Big)^{\min(n,p_\alpha)}\Big]\frac{x^n}{n!}
\]
and
\[
\eta_\alpha = \frac{4tc_\alpha}{\displaystyle \sum_{\beta\in\mathscr{A}} \Big(\frac{\mathbb{E}[(b_\beta-Y_\beta)^2]}{\mathbb{E}[b_\beta-Y_\beta]}\Big)^2}.
\]
Then
\[
\mathbb{P}(X\leqslant \mathbb{E}X-t) \leqslant \exp \Bigg\{-\frac{2t^2}{ \displaystyle \chi^*(\mathscr{A})\sum_{\alpha\in\mathscr{A}} c_\alpha^2 \Big[\frac{g_\alpha''(\eta_\alpha)}{g_\alpha'(\eta_\alpha)}\Big]^2}\Bigg\}.
\]
\end{theorem}
\begin{proof}
We prove the upper-tail inequality. Set
\[
\widetilde{Y}_\alpha:=Y_\alpha-a_\alpha, \qquad  \Delta_\alpha(y):=\left[\frac{f_\alpha''(y)}{f_\alpha'(y)}\right]^2.
\]
Let $\{(\mathscr{A}_j,w_j)\}_j$ be any exact proper fractional cover of $\mathscr{A}$, and write $
W:=\sum_jw_j$. For each $j$, define
\[
X_j:=\sum_{\alpha\in\mathscr{A}_j}\bigl(\widetilde{Y}_\alpha-\mathbb{E}\widetilde{Y}_\alpha\bigr).
\]
Then by Lemma \ref{lem:31}, 
\[
X-\mathbb{E}X=\sum_jw_jX_j.
\] 
Since $\sum_jw_j/W=1$, the generalized Hölder inequality gives, for $s>0$,
\[
\mathbb{E}\exp\bigl(s(X-\mathbb{E}X)\bigr)\leqslant\prod_j\left(\mathbb{E}\exp(sWX_j)\right)^{w_j/W}.
\]
The cover is proper, so the random variables indexed by each $\mathscr{A}_j$ are mutually independent. Applying Theorem~\ref{thm:1} yields
\begin{align*}
\mathbb{E}\exp(sWX_j)&=\prod_{\alpha\in\mathscr{A}_j}\mathbb{E}\exp\bigl(sW(\widetilde{Y}_\alpha-\mathbb{E}\widetilde{Y}_\alpha)\bigr)\\
&\leqslant \exp\Big\{\frac{s^2W^2}{8}\sum_{\alpha\in\mathscr{A}_j}c_\alpha^2\Delta_\alpha(Wsc_\alpha)\Big\}.
\end{align*}
Consequently, by Lemma \ref{lem:31}, we obtain
\[
\mathbb{E}\exp\bigl(s(X-\mathbb{E}X)\bigr)\leqslant \exp \Big\{\frac{s^2W}{8}\sum_{\alpha\in\mathscr{A}}c_\alpha^2\Delta_\alpha(Wsc_\alpha)\Big\}.
\]
Markov's inequality therefore implies
\begin{align*}
\mathbb{P}(X-\mathbb{E}X\geqslant t) &=\mathbb{P}\left(\exp\bigl(s(X-\mathbb{E}X)\bigr)\geqslant\exp(st)\right)\\
&\leqslant \exp(-st)\, \mathbb{E}\exp(s(X-\mathbb{E}X))\\
& \leqslant \exp\Big\{-st+\frac{s^2W}{8}\sum_{\alpha\in\mathscr{A}}c_\alpha^2\Delta_\alpha(Wsc_\alpha) \Big\}.
\end{align*}
Write $S_0:=\sum_{\beta\in\mathscr{A}}c_\beta^2\Delta_\beta(0)$ and $S_\theta:=\sum_{\beta\in\mathscr{A}}c_\beta^2\Delta_\beta(\theta_\beta)$. Since each $\Delta_\beta$ is increasing on $[0,\infty)$, we find $S_\theta\geqslant S_0>0$ when $\theta_\beta\geqslant 0$. Choose
\[
s:=\frac{4t}{WS_\theta}, \qquad \theta_\alpha:=\frac{4tc_\alpha}{S_0}.
\]
Then $Wsc_\alpha={4tc_\alpha}/{S_\theta}\leqslant{4tc_\alpha}/{S_0}=\theta_\alpha$. Hence $\Delta_\alpha(Wsc_\alpha)\leqslant \Delta_\alpha(\theta_\alpha)$, and it follows that
\begin{align*}
-st+\frac{s^2W}{8}\sum_{\alpha\in\mathscr{A}}c_\alpha^2\Delta_\alpha(Wsc_\alpha) & \leqslant -st+\frac{s^2W}{8}S_\theta 
=-\frac{2t^2}{WS_\theta}.
\end{align*}
Therefore,
\[
\mathbb{P}(X\geqslant \mathbb{E}X+t)\leqslant \exp\Bigg\{-\frac{2t^2}{W\displaystyle\sum_{\alpha\in\mathscr{A}}c_\alpha^2\Delta_\alpha(\theta_\alpha)}\Bigg\}.
\]
By Lemma \ref{lemm:exact}, the infimum over exact proper fractional covers equals $\chi^*(\mathscr{A})$. Taking a sequence with total weights $W\to\chi^*(\mathscr{A})$ gives
\[
\mathbb{P}(X \geqslant\mathbb{E}X+t)\leqslant\exp \Bigg\{-\frac{2t^2}{\chi^*(\mathscr{A})\displaystyle\sum_{\alpha\in\mathscr{A}}c_\alpha^2\Delta_\alpha(\theta_\alpha)}\Bigg\}.
\]
Finally, since $p_\beta\geqslant 2$, $f_\beta'(0)={\mathbb{E}[Y_\beta-a_\beta]}/{c_\beta}$ and $f_\beta''(0)={\mathbb{E}[(Y_\beta-a_\beta)^2]}/{c_\beta^2}$. Consequently,
\[
c_\beta^2\Delta_\beta(0)=\left(\frac{\mathbb{E}[(Y_\beta-a_\beta)^2]}{\mathbb{E}[Y_\beta-a_\beta]}\right)^2.
\]
This identifies $S_0$ with the denominator used in the definition of $\theta_\alpha$ and proves the upper-tail inequality. 

The lower-tail bound follows by applying the same argument to $Z_\alpha=b_\alpha-Y_\alpha$, which preserves the dependence structure and $\chi^*(\mathscr{A})$ and yields $g_\alpha$ and $\eta_\alpha$.
\end{proof}

Using ${f_\alpha''}/{f_\alpha'}\leqslant 1$ and ${g_\alpha''}/{g_\alpha'}\leqslant 1$, we recover Janson's concentration inequality as a corollary.

\begin{corollary}[\cite{Janson2004}, Theorem 2.1]
Let $\{Y_{\alpha}\}_{\alpha\in\mathscr{A}}$ be a family of random variables. Let \[
X=\sum_{\alpha\in\mathscr{A}}Y_\alpha
\] 
with $a_{\alpha} \leqslant Y_{\alpha} \leqslant b_{\alpha}$ for every $\alpha \in \mathscr{A}$ and some real numbers $a_{\alpha}$ and $b_{\alpha}$. Then, for $t>0$,
\[
\mathbb{P}(X \geqslant \mathbb{E} X+t) \leqslant \exp \left(-2 \frac{t^{2}}{\chi^{*}(\mathscr{A}) \Sigma_{\alpha \in \mathscr{A}}\left(b_{\alpha}-a_{\alpha}\right)^{2}}\right) .
\]
The same estimate holds for $\mathbb{P}(X \leqslant \mathbb{E} X-t)$.
\end{corollary}
\begin{proof}
Set $p_\alpha=2$ for every $\alpha\in\mathscr{A}$. Applying Theorem~\ref{thm:1} to $0\leqslant Y_\alpha-a_\alpha \leqslant b_{\alpha}-a_{\alpha}$ gives
${f_\alpha''(\theta_\alpha)}/{f_\alpha'(\theta_\alpha)}\leqslant 1.$
Hence, by the preceding theorem,
\[
\mathbb{P}(X\geqslant\mathbb{E}X+t) \leqslant \exp\left\{
-\frac{2t^2}{\chi^*(\mathscr{A})
\sum_{\alpha\in\mathscr{A}} (b_{\alpha}-a_{\alpha})^2}
\right\}.
\]
The result follows.
\end{proof}

In the independent case, $\chi^*(\mathscr{A})=1$. Taking $p_\alpha=p$ for all $\alpha\in\mathscr{A}$, our main theorem recovers the following result of Light.

\begin{corollary}[\cite{Light2023}, Theorem 2]
Let $\{Y_{\alpha}\}_{\alpha\in\mathscr{A}}$ be a family of
independent random variables satisfying $\mathbb{P}(a_\alpha\leqslant Y_\alpha\leqslant b_\alpha)=1$ and $\mathbb{P}(Y_\alpha>a_\alpha)>0$, where $a_\alpha<b_\alpha$ are real numbers. Let $p\geqslant 2$ be an integer and set
\[
X=\sum_{\alpha\in\mathscr{A}}Y_\alpha, \qquad c_\alpha=b_\alpha-a_\alpha.
\]
Define
\[
f_\alpha(x) = \sum_{n=0}^{\infty} \mathbb{E}\Big[ \Big(\frac{Y_\alpha-a_\alpha}{c_\alpha}\Big)^{\min(n,p)} \Big]\frac{x^n}{n!}
\]
and
\[
\theta_\alpha = \frac{4tc_\alpha}{
\displaystyle\sum_{\beta\in\mathscr{A}}
\Big(\frac{\mathbb{E}[(Y_\beta-a_\beta)^2]}{\mathbb{E}[Y_\beta-a_\beta]}\Big)^2}.
\]
Then, for every $t>0$,
\[
\mathbb{P}(X\geqslant\mathbb{E}X+t) \leqslant \exp\Bigg\{
-\frac{2t^2}{\displaystyle\sum_{\alpha\in\mathscr{A}}
c_\alpha^2
\Big[\frac{f_\alpha''(\theta_\alpha)}{f_\alpha'(\theta_\alpha)}\Big]^2}
\Bigg\}.
\]
\end{corollary}
\begin{proof}
Since the random variables $\{Y_\alpha\}_{\alpha\in\mathscr{A}}$
are mutually independent, $\chi^*(\mathscr{A})=1$. The corollary follows directly from the preceding theorem.
\end{proof}

\section{Bennett type inequalities}

We next establish a Bennett-type inequality for sums of random variables that are bounded above and may be dependent. The bound incorporates moment information and the dependence structure through a proper exact fractional cover.

\begin{theorem}\label{thm:bennett}
Let $p\geqslant 2$ be an integer, and let
\[
X=\sum_{\alpha\in\mathscr{A}}Y_\alpha,
\]
where $Y_\alpha\in L^p$ and $Y_\alpha\leqslant b$ almost surely for every $\alpha\in\mathscr{A}$,
with $b>0$. Let $\{(\mathscr{A}_j,w_j)\}_j$ be a proper exact
fractional cover of $\mathscr{A}$, and set $W=\sum_j w_j$. Suppose that $S>0$ and $\sigma_2,\ldots,\sigma_{p-1}\in\mathbb{R}$ satisfy
\[
S\geqslant\sum_{\alpha\in\mathscr{A}} \mathbb{E}\bigl[\max(Y_\alpha^p,0)\bigr], \qquad
\sigma_k\geqslant\sum_{\alpha\in\mathscr{A}} \mathbb{E}[Y_\alpha^k], \quad 2\leqslant k\leqslant p-1.
\]
Define
\[
c:=\frac{b^{p-1}}{S}, \qquad \psi(x):=1+x+\sum_{k=2}^{p-1} (1-c\sigma_k b^{-(k-1)})\frac{x^k}{k!}.
\]
Then, for every $t>0$,
\begin{equation}\label{eq:main-tail-bound}
\mathbb{P}(X\geqslant\mathbb{E}X+t) \leqslant \exp\Big\{-\frac{1}{Wbc}
\max_{\substack{y\geqslant0\\\psi'(y)+tc=e^y}} \left[\psi(y)-\psi'(y)+tc(y-1)\right] \Big\}.
\end{equation}
Moreover, if $\sigma_k\geqslant0$ for every odd integer
$k$ with $3\leqslant k\leqslant p-1$, then
$\psi'(y)+tc=e^y$ has a unique positive solution $y_\ast$.
In this case, the bound becomes
\[
\mathbb{P}(X\geqslant\mathbb{E}X+t) \leqslant \exp\left\{-\frac{\psi(y_\ast)-\psi'(y_\ast)+tc(y_\ast-1)}{Wbc}\right\}.
\]
\end{theorem}
\begin{proof}
Let $\{(\mathscr{A}_j,w_j)\}_j$ be any exact proper fractional cover of $\mathscr{A}$, and define
\begin{align*}
X_j &:=\sum_{\alpha\in\mathscr{A}_j}\bigl(Y_\alpha-\mathbb{E} Y_\alpha\bigr), \\
S_j &:= \sum_{\alpha\in\mathscr{A}_j}\mathbb{E} \max(Y_\alpha^p, 0), \\
\sigma_{k, j} &:= \sum_{\alpha\in\mathscr{A}_j}\mathbb{E} (Y_\alpha^k),
\end{align*}
for each $j$ and for $2\leqslant k\leqslant p-1$. Then by Lemma~\ref{lem:31}, we have
\begin{align*}
X-\mathbb{E}X &=\sum_jw_jX_j, \\ 
\sum_{\alpha\in\mathscr{A}}\mathbb{E} [\max(Y_\alpha^p, 0)] &= \sum_jw_j S_j, \\ 
\sum_{\alpha\in\mathscr{A}}\mathbb{E} [Y_\alpha^k]&= \sum_jw_j \sigma_{k, j}. 
\end{align*}
Since $\sum_jw_j/W=1$, the generalized Hölder inequality gives
\[
\mathbb{E}\exp\bigl(u(X-\mathbb{E}X)\bigr) \leqslant \prod_j\left(\mathbb{E}\exp(uWX_j)\right)^{w_j/W}
\]
for every $u\geqslant 0$. By Lemma~\ref{lemm:main} and the inequality $1+x\leqslant e^x$, we have
\begin{align*}
\mathbb{E} \exp (u Y_{\alpha} ) &\leqslant \frac{\mathbb{E} \max (Y_{\alpha}^{p}, 0)}{b^{p}} T_{p+1}(ub)+1+\sum_{k=1}^{p-1} \frac{\mathbb{E}(Y_{\alpha}^{k})}{k!} u^k \\
&\leqslant \exp \Big\{\frac{\mathbb{E} \max(Y_{\alpha}^{p}, 0)}{b^{p}} T_{p+1}(ub)+\sum_{k=1}^{p-1} \frac{\mathbb{E}(Y_{\alpha}^{k})}{k!} u^k \Big\} 
\end{align*}
for every $u\geqslant 0$ and for every $\alpha \in \mathscr{A}$. Thus,
\[
\mathbb{E} \exp(u(Y_{\alpha}-\mathbb{E}Y_{\alpha})) \leqslant \exp \Big\{\frac{\mathbb{E}\max(Y_{\alpha}^{p}, 0)}{b^{p}} T_{p+1}(ub)+ \sum_{k=2}^{p-1} \frac{\mathbb{E}(Y_{\alpha}^{k})}{k!} u^k \Big\}.
\] 
The cover is proper, so the random variables indexed by each $\mathscr{A}_j$ are mutually independent. So 
\begin{align*}
\mathbb{E}\exp(uWX_j)&=\prod_{\alpha\in\mathscr{A}_j}\mathbb{E}\exp\bigl(uW(Y_\alpha-\mathbb{E} Y_\alpha)\bigr)\\
&\leqslant \exp \Big\{\frac{S_j}{b^{p}} T_{p+1}(uWb)+ \sum_{k=2}^{p-1} \frac{\sigma_{k, j}}{k!} (uW)^k \Big\}.
\end{align*}
Therefore, by the assumptions, we obtain
\begin{align*}
\mathbb{E}\exp\bigl(u(X-\mathbb{E}X)\bigr) & \leqslant \exp \Big\{\frac{\sum_jw_jS_j}{Wb^p}T_{p+1}(uWb)+ \sum_{k=2}^{p-1} \Big[\frac{\sum_jw_j\sigma_{k, j}}{Wk!}\Big](uW)^k\Big\} \\
&\leqslant  \exp\Big\{\frac{g(uWb)}{W}\Big\},
\end{align*}
where  
\begin{align*}
g(x) := \frac{S}{b^p}T_{p+1}(x)+ \sum_{k=2}^{p-1} \Big(\frac{\sigma_{k}}{b^k k!}\Big) x^k  = -\frac{S}{b^p} [\psi(x)-e^x]. 
\end{align*}
By Markov’s inequality, for every $u>0$,
\begin{align*}
\mathbb{P}(X\geqslant \mathbb{E}X+t) &\leqslant \exp(-ut)\,\mathbb{E}\exp\bigl(u(X-\mathbb{E}X)\bigr) \\
&\leqslant  \exp\Big\{-\frac{S}{Wb^p}\Big[\frac{utWb^p}{S}+\psi(uWb)-e^{uWb}\Big]\Big\} \\ 
&\leqslant  \exp\Big\{-\frac{1}{Wbc} f(uWb)\Big\},
\end{align*}
where $f(x)=tcx+\psi(x)-e^x$. Since $f$ is continuous and $f(x)\to-\infty$ as $x\to\infty$, it attains a global maximum on $[0,\infty)$. Moreover, $f'(0)=tc>0$, so every maximizer $y_*$ satisfies
$y_*>0$ and $f'(y_*)=0$. Hence,
\[
y_*\in A := \{y\geqslant 0 \mid f'(y)=0\}.
\]
For every $y\in A$, we have $tc+\psi'(y)=e^y$, and hence
\[
f(y)=\psi(y)-\psi'(y)+tc(y-1).
\]
Since a global maximizer of $f$ belongs to $A$, we obtain
\[
\mathbb{P}(X\geqslant \mathbb{E}X+t) \leqslant \exp\Big\{-\frac{1}{Wbc}\max_{y\in A}\, \big[\psi(y)-\psi'(y)+tc(y-1)\big]\Big\}
\]
which proves \eqref{eq:main-tail-bound}. 
By the assumptions, $\sigma_k\geqslant0$ for every $2\leqslant k\leqslant p-1$, this follows from
$\sigma_k\geqslant\sum_{\alpha\in\mathscr A} \mathbb E[Y_\alpha^k]\geqslant0$ for even $k$,
and from the additional hypothesis for odd $k$. Put \[h(x)=e^x-\psi'(x)-tc.\] Then $h(0)=-tc<0$, $h(x)\to+\infty$ as $x\to\infty$, and
\[
h'(x)=e^x-\sum_{k=0}^{p-3}\frac{x^k}{k!} +\sum_{k=2}^{p-1} \frac{c b^{-(k-1)}\sigma_k}{(k-2)!}x^{k-2}>0
\]
for all $x>0$. Hence $h$ has a unique positive zero $y^\ast$, so $A=\{y^\ast\}$. The special-case bound follows from \eqref{eq:main-tail-bound}, completing the proof.
\end{proof}

For $p=2$, Theorem~\ref{thm:bennett} yields the following explicit bound.

\begin{corollary}\label{thm:cor22}
Let
\[
X=\sum_{\alpha\in\mathscr{A}}Y_\alpha,
\]
where $Y_\alpha\in L^2$ and $Y_\alpha\leqslant b$ almost surely for every $\alpha\in\mathscr{A}$, with $b>0$. Let $\{(\mathscr{A}_j,w_j)\}_j$ be a proper exact fractional cover of $\mathscr{A}$, and set $W:=\sum_j w_j$. Suppose that $S>0$ satisfies
\[
S\geqslant\sum_{\alpha\in\mathscr{A}} \mathbb{E}[Y_\alpha^2].
\]
Then, for every $t>0$,
\[
\mathbb{P}(X\geqslant\mathbb{E}X+t) \leqslant \exp\left\{ -\frac{S}{Wb^2} \left[\left(1+\frac{tb}{S}\right)\log\left(1+\frac{tb}{S}\right)-\frac{tb}{S}\right]
\right\}.
\]
\end{corollary}
\begin{proof}
Applying Theorem~\ref{thm:bennett} with $p=2$, we have $\psi(x)=1+x$ and $c={b}/{S}$. Hence,
\[
\psi(x)-\psi'(x)+tc(x-1) =(1+tc)x-tc.
\]
Since $e^y=1+tc$ has the unique solution $y=\log(1+tc)$.
Consequently, Theorem~\ref{thm:bennett} yields
\[
\mathbb{P}(X\geqslant \mathbb{E}X+t) \leqslant \exp\Big\{-\frac{1}{Wbc} \bigl[(1+tc)\log(1+tc)-tc\bigr]\Big\}.
\]
Substituting $c=b/S$ gives the claimed inequality.
\end{proof}

For $p=3$, Theorem~\ref{thm:bennett} yields the following explicit bound, with $y_\ast$ characterized by a scalar equation.

\begin{corollary}\label{thm:cor2}
Let
\[
X=\sum_{\alpha\in\mathscr{A}}Y_\alpha,
\]
where $Y_\alpha\in L^3$ and $Y_\alpha\leqslant b$ almost surely for every $\alpha\in\mathscr{A}$, with $b>0$. Let $\{(\mathscr{A}_j,w_j)\}_j$ be a proper exact fractional cover of $\mathscr{A}$, and set $W:=\sum_j w_j$. Suppose that 
\[
S=\sum_{\alpha\in\mathscr{A}}\mathbb{E}\bigl[\max(Y_\alpha^3,0)\bigr]>0,
\qquad \sigma_2=\sum_{\alpha\in\mathscr{A}}\mathbb{E}[Y_\alpha^2].
\]
Then, for every $t>0$,
\[
\mathbb{P}(X\geqslant\mathbb{E}X+t) \leqslant \exp\left\{\frac{1}{W} \left[\frac{t}{b}- \Big(\frac{t}{b}+\frac{\sigma_2}{b^2}\Big)y_\ast+\Big(\frac{\sigma_2}{2b^2}-\frac{S}{2b^3}\Big)y_\ast^2 \right]
\right\},
\]
where $y_\ast>0$ is the unique solution of
\begin{equation}\label{eq:lambert}
e^{y} = 1+\frac{tb^2}{S} +\left(1-\frac{b\sigma_2}{S}\right)y.
\end{equation}
\end{corollary}
\begin{proof}
Applying Theorem~\ref{thm:bennett} with $p=3$, we have
\[
c=\frac{b^2}{S}, \qquad \psi(x)=1+x+\frac12\left(1-\frac{b\sigma_2}{S}\right)x^2. 
\] 
Consequently, the equation $\psi'(y)+tc=e^y$ becomes
\[
e^y=1+\frac{tb^2}{S} +\left(1-\frac{b\sigma_2}{S}\right)y,
\]
which has a unique positive solution, denoted by $y_\ast$ since $\sigma_2\geqslant0$. Therefore, Theorem~\ref{thm:bennett},
\begin{align*}
\mathbb{P}(X\geqslant\mathbb{E}X+t) &\leqslant \exp\left\{-\frac{\psi(y_\ast)-\psi'(y_\ast)+tc(y_\ast-1)}{Wbc}\right\} \\
&= \exp\left\{\frac{1}{W} \left[\frac{t}{b}- \Big(\frac{t}{b}+\frac{\sigma_2}{b^2}\Big)y_\ast+\Big(\frac{\sigma_2}{2b^2}-\frac{S}{2b^3}\Big)y_\ast^2 \right]
\right\}.
\end{align*}
This proves the corollary.
\end{proof}

\begin{remark}
Suppose that 
\[
\alpha_0:=1+\frac{tb^2}{S}, \qquad \alpha_1:=-\left(1-\frac{b\sigma_2}{S}\right)>0.
\] 
Then \eqref{eq:lambert} can be written as $\alpha_0-\alpha_1 y=\exp(y)$. Setting $x:=\frac{\alpha_0}{\alpha_1}-y$, we obtain
\[
\alpha_1 x=\exp\Big(\frac{\alpha_0}{\alpha_1}-x\Big),
\]
and hence
\[
x\exp(x)=\frac{\exp(\alpha_0/\alpha_1)}{\alpha_1}.
\]
By the definition of the Lambert $W$-function, 
\[
x=W_0\Big(\frac{\exp(\alpha_0/\alpha_1)}{\alpha_1}\Big),
\]
where $W_0$ denotes the principal branch. Therefore, the unique solution of \eqref{eq:lambert} is
\[
y_\ast =\frac{\alpha_0}{\alpha_1} -W_0\Big(\frac{\exp(\alpha_0/\alpha_1)}{\alpha_1}\Big).
\]
Thus, the parameter $y_\ast$ appearing in Corollary~\ref{thm:cor2} admits an explicit representation in terms of the Lambert $W$-function.
\end{remark}

\begin{remark}
The parameter $W$ in our Bennett-type inequality and its two corollaries can be replaced by $\chi^*(\mathscr{A})$.
\end{remark}

\begin{remark}
Our Bennett-type inequality and its two corollaries extend the corresponding results of Theorem 3 \cite{Light2023} to dependent random variables, while recovering them when $\chi^*(\mathscr{A})=1$.
\end{remark}

Finally, we use Corollary~\ref{thm:cor22} to establish the following result of \cite[Theorem~3.4]{Janson2004}.

\begin{corollary}[\cite{Janson2004}, Theorem 3.4]
Suppose that
\[
X=\sum_{\alpha\in\mathscr{A}}Y_\alpha,
\]
where $Y_\alpha-\mathbb{E}Y_\alpha\leqslant b$ almost surely for some $b>0$ and every $\alpha\in\mathscr{A}$. Let $\{(\mathscr{A}_j,w_j)\}_j$ be a proper fractional cover of $\mathscr{A}$, and set $W:=\sum_jw_j$. Define
\[
S:=\sum_{\alpha\in\mathscr{A}}\operatorname{Var}(Y_\alpha)>0, \qquad
\sigma_j^2:=\sum_{\alpha\in\mathscr{A}_j} \operatorname{Var}(Y_\alpha).
\]
Then, for every $t\geqslant0$,
\[
\mathbb{P}(X\geqslant\mathbb{E}X+t) \leqslant \exp\left\{-\frac{S}{b^2W} \varphi\left(\frac{btW}{US}\right)\right\},
\]
where $\varphi(x):=(1+x)\log(1+x)-x$ and
\[
U:=\sum_jw_j
\max\left(1,\frac{\sigma_j\sqrt{W}}{\sqrt{S}}\right).
\]
\end{corollary}
\begin{proof}
There exists a proper exact fractional cover with total weight $W_0\leqslant W$. Set
$Z_\alpha:=Y_\alpha-\mathbb{E}Y_\alpha$. Then $\mathbb{E}Z_\alpha=0$, $Z_\alpha\leqslant b$ almost surely, and
\[
\sum_{\alpha\in\mathscr{A}}\mathbb{E}[Z_\alpha^2]=S.
\]
Applying Corollary~\ref{thm:cor22} to $\{Z_\alpha\}_{\alpha\in\mathscr{A}}$
with the exact fractional cover yields
\[
\mathbb{P}(X\geqslant\mathbb{E}X+t) \leqslant \exp\left\{-\frac{S}{W_0b^2} \varphi\left(\frac{bt}{S}\right) \right\}.
\]
Since $U\geqslant W\geqslant W_0$ and $\varphi$ is nondecreasing
on $[0,\infty)$, we obtain
\[
\frac{S}{W_0b^2}\varphi\left(\frac{bt}{S}\right) \geqslant \frac{S}{Wb^2} \varphi\left(\frac{bt}{S}\right) \geqslant \frac{S}{Wb^2}\varphi\left(\frac{btW}{US}\right).
\]
Since the exponential function is increasing, the preceding
inequality implies
\[
\exp\left\{-\frac{S}{W_0b^2}\varphi\left(\frac{bt}{S}\right)\right\} \leqslant
\exp\left\{-\frac{S}{Wb^2}\varphi\left(\frac{btW}{US}\right)\right\}.
\]
Consequently,
\[
\mathbb{P}(X\geqslant\mathbb{E}X+t) \leqslant \exp\left\{-\frac{S}{Wb^2} \varphi\left(\frac{btW}{US}\right)\right\},
\]
which proves the result.
\end{proof}

\section*{Acknowledgements}
The authors thank the referees for their careful reading of the manuscript and for their valuable suggestions.

\bibliographystyle{alea3}
\bibliography{example}

@article{Janson2004,
  AUTHOR = {Janson, S.},
  TITLE = {Large deviations for sums of partly dependent random variables},
  JOURNAL = {Random Structures \& Algorithms},
  VOLUME = {24},
  YEAR = {2004},
  PAGES = {234--248},
  DOI = {10.1002/rsa.20008},
  URL = {https://doi.org/10.1002/rsa.20008}
}

@article{Light2023,
  AUTHOR = {Light, B.},
  TITLE = {Improving {H}oeffding's inequality using higher moments information},
  JOURNAL = {Statist. Probab. Lett.},
  VOLUME = {201},
  YEAR = {2023},
  PAGES = {109882},
  DOI = {10.1016/j.spl.2023.109882},
  URL = {https://doi.org/10.1016/j.spl.2023.109882}
}

@article{Bennett1962,
  AUTHOR = {Bennett, G.},
  TITLE = {Probability inequalities for the sum of independent random variables},
  JOURNAL = {J. Amer. Statist. Assoc.},
  VOLUME = {57},
  YEAR = {1962},
  PAGES = {33--45},
  DOI = {10.1080/01621459.1962.10482149},
  URL = {https://doi.org/10.1080/01621459.1962.10482149}
}

@book{AlonSpencer2004,
  AUTHOR = {Alon, N. and Spencer, J. H.},
  TITLE = {The Probabilistic Method},
  PUBLISHER = {John Wiley \& Sons},
  YEAR = {2004}
}

@incollection{Hoeffding1994,
  AUTHOR = {Hoeffding, W.},
  TITLE = {Probability inequalities for sums of bounded random variables},
  BOOKTITLE = {The Collected Works of Wassily Hoeffding},
  PUBLISHER = {Springer},
  YEAR = {1994},
  PAGES = {409--426}
}

@book{JansonLuczakRucinski2000,
  AUTHOR = {Janson, S. and Luczak, T. and Rucinski, A.},
  TITLE = {Random Graphs},
  PUBLISHER = {Wiley},
  ADDRESS = {New York},
  YEAR = {2000}
}

@article{JansonRucinski2002,
  AUTHOR = {Janson, S. and Rucinski, A.},
  TITLE = {The infamous upper tail},
  JOURNAL = {Random Structures Algorithms},
  VOLUME = {20},
  NUMBER = {3},
  YEAR = {2002},
  PAGES = {317--342}
}

\end{document}